\documentclass[a4paper,11pt]{article}
\usepackage{amsmath,amsthm,amssymb,dsfont,graphicx,xspace,epsfig}
\usepackage[dvipsnames]{xcolor}
\usepackage[T1]{fontenc}
\usepackage[plain]{fullpage}
\usepackage{thm-restate}
\usepackage[hidelinks]{hyperref}
\usepackage{bm}
\usepackage{color}
\usepackage{mathrsfs}
\usepackage{cleveref}
\usepackage[shortlabels]{enumitem}
\usepackage{float}
\usepackage{dutchcal}
\usepackage{pict2e}
\usepackage{mathtools}
\usepackage{tikz}
\usepackage{subfigure}
\usepackage{xstring,refcount}
\usepackage{authblk}
\usepackage{comment}

\makeatletter
\renewcommand\thmt@autorefsetup{%
  \@xa\def\csname\thmt@envname autorefname\@xa\endcsname\@xa{\thmt@thmname}%
}
\makeatother

\newtheorem{theorem}{Theorem}
\newtheorem{lemma}[theorem]{Lemma}

\newtheorem{conjecture}[theorem]{Conjecture}

\newtheorem{claim}{Claim}[theorem]
\newcounter{oldthm}{}
\def\@extractthmnum#1.#2{#2}

\theoremstyle{definition}

\newcommand{\opentriangle}{
  \raisebox{0.2pt}{\makebox[0.77778em]{
    \setlength{\unitlength}{0.6em}
    \linethickness{0.4pt}
    \begin{picture}(1,1)
    \polygon(0,0)(1,0)(1,1)
    \end{picture}
  }}
}

\makeatletter
\newcommand{\overleftrightsmallarrow}{\mathpalette{\overarrowsmall@\leftrightarrowfill@}}
\newcommand{\overrightsmallarrow}{\mathpalette{\overarrowsmall@\rightarrowfill@}}
\newcommand{\overleftsmallarrow}{\mathpalette{\overarrowsmall@\leftarrowfill@}}
\newcommand{\overarrowsmall@}[3]{%
  \vbox{%
    \ialign{%
      ##\crcr
      #1{\smaller@style{#2}}\crcr
      \noalign{\nointerlineskip}%
      $\m@th\hfil#2#3\hfil$\crcr
    }%
  }%
}
\def\smaller@style#1{%
  \ifx#1\displaystyle\scriptstyle\else
    \ifx#1\textstyle\scriptstyle\else
      \scriptscriptstyle
    \fi
  \fi
}
\makeatother

\renewcommand{\epsilon}{\varepsilon}

\renewcommand{\phi}{\varphi}

\let\leq\leqslant
\let\geq\geqslant

\hypersetup{
    colorlinks,
    linkcolor={red!50!black},
    citecolor={blue!50!black},
    urlcolor={blue!80!black}
}

\title{Superlinear acyclic sets in orientations of line graphs of bipartite regular graphs}

\author[,1]{A. Harutyunyan\thanks{Research supported by ANR-21-CE48-0012.}}
\author[2]{S. Houdaigoui}
\author[,3]{L. Picasarri-Arrieta\thanks{Research supported by JSPS Kakenhi 26K21777 and JP25K24465 and by JST ASPIRE JPMJAP2302.}}
\author[,4]{G. Puig i Surroca\protect\footnotemark[1]$^,$\thanks{Research supported by MICINN PID2022-137283NB-C22.}}

\affil[1]{LAMSADE, Université Paris Dauphine-PSL, Paris, France}
\affil[2]{Center for Data-driven Science and Artificial Intelligence, Tohoku University, Sendai, Japan}
\affil[3]{National Institute of Informatics, Tokyo, Japan}
\affil[4]{Department of Algebra and Geometry, Faculty of Mathematics, Physics and Informatics, Comenius University, Bratislava, Slovakia}
\date{}

\begin{document}

\maketitle

\begin{abstract}

We describe a way of obtaining an acyclic set of size $\Omega(n\ln\ln d)$ in an arbitrary orientation of the line graph of a $d$-regular bipartite graph of order $2n$.

\medskip

\noindent{}{\bf Keywords:} acyclic set, oriented graph, line graph.
\end{abstract}

All graphs and digraphs considered are finite and simple (loops and multiple edges/arcs are not allowed).

\medskip

Given a graph $G$ of order $n$ and average degree $d$, the greedy algorithm produces an independent set of size at least $n/(d+1)$. While for a general graph this is best-possible
, it is well-known that, in the case of triangle-free graphs, the bound can be improved to $(1+o(1))n\ln d/d$ as $d\rightarrow\infty$~\cite{Shearer1983}. An \emph{acyclic set} of a digraph $D$ is a set 
 of vertices of $D$ that induces a subgraph without any directed cycle. 
Acyclic sets can be thought of as a generalisation of independent sets of undirected graphs, and in many aspects they exhibit a similar behaviour. For instance, any digraph $D$ of order $n$ and average out-degree $d$ has an acyclic set of size at least $n/(d+1)$, and this is best-possible~\cite{JacobMeyniel1983}. Aharoni, Berger and Kfir~\cite{AharoniBergerKfir2008} have conjectured that, analogously to triangle-free graphs, digon-free digraphs (i.e.~digraphs without directed $2$-cycles, also known as \emph{oriented graphs}) admit a better bound. We denote by $\vec\alpha(D)$ the maximum size of an acyclic set of $D$.

\begin{conjecture}\label{conj:ABK}\emph{\cite{AharoniBergerKfir2008}} If $D$ is an oriented graph of order $n$ and average out-degree $d$, then $\vec\alpha(D)\geq (1+o(1))n\log_2 d/d$ as $d\rightarrow\infty$.
\end{conjecture}

The colouring counterpart of this conjecture, formulated much earlier by Erd\H os and Neumann-Lara~\cite{Erdos1980}, is one of the oldest open problems in the field of digraph colouring. It is not even known if, for a general oriented graph $D$, Conjecture~\ref{conj:ABK} holds up to a constant factor. A simple trick shows that it does hold (up to a constant factor) when no in-neighbourhood of 
$D$ induces any arc. (Choose a linear order of the vertices, eliminate the forward arcs, and transform the remaining arcs into edges. The resulting graph is triangle-free, and its independent sets are acyclic sets of $D$.) It also holds (up to a constant factor) in the opposite case: when every in-neighbourhood of $D$ induces a tournament~\cite[Proposition~4.5]{Puig2026}. The orientations of claw-free graphs form another digraph class that may be interesting for testing the current methods. In this note, we provide the following non-trivial bound for a special subclass of them.

\begin{theorem}\label{thm:main} 
There is a constant $c>0$ such that the following holds. Let $G$ be a $d$-regular bipartite graph ($d\geq 2$) of order $2n$, and $D$ any orientation of the line graph of $G$. Then, $\vec\alpha(D)\geq cn\ln\ln d$.
\end{theorem}

To our knowledge, such a superlinear bound was previously unknown already for the complete bipartite graph $K_{n,n}$. If the conjecture of Erd\H os and Neumann-Lara was wrong, the line graph of $K_{n,n}$ would be a natural candidate for being a counterexample (cf.~\cite[Question~8.4.8]{Picasarri-Arrieta2024}). More generally, line graphs of regular graphs are interesting from this point of view, because they are counterexamples to the analogous question for subcolourings (i.e.~partitions in which each colour class induces a disjoint union of complete graphs)~\cite[Proposition~1]{FialaLe2007}.

For the proof of Theorem~\ref{thm:main}, we will need the following lemma about tournaments.

\begin{lemma}\label{lem:balanced} Every tournament of order $n$ has a vertex with in- and out-degree at least $\lfloor(n+1)/4\rfloor$.
\end{lemma}
\begin{proof}
By~\cite[Proposition 2.2.2]{Bang-JensenHavet2018}, for any positive integer $k$, every tournament $T$ has at most $2k-1$ vertices with out-degree less than $k$. Let $n$ be the order of $T$. By choosing $k=\lfloor(n+1)/4\rfloor$, we get that $T$ has at least $n-2\lfloor(n+1)/4\rfloor+1\geq(n+1)/2$ vertices with out-degree at least $\lfloor(n+1)/4\rfloor$. Similarly, $T$ has at least $(n+1)/2$ vertices with in-degree at least $\lfloor(n+1)/4\rfloor$, so the claim follows.
\end{proof}

\begin{proof}[Proof of Theorem~\ref{thm:main}]
We may assume that $d$ is large enough. Let $X$ and $Y$ be the two classes of vertices in the bipartition of $G$, and let $G_0=G$. We perform several rounds of a certain process. At round $i$, we are given a subgraph $G_{i-1}$ of $G$, and we select some of its edges. Then, through a series of edge eliminations, we obtain a new subgraph $G_i$ and continue with the round $i+1$. At the end, the selected edges will form an acyclic set $S$ of $D$ of the desired size.

Let us describe round $i$. First, we pick a vertex $x\in X$ that has degree at least $d^{1/2}$ in $G_{i-1}$ (if such a vertex cannot be found, the process terminates after $i-1$ rounds), and let $G^0_{i-1}=G_{i-1}$. Then, we repeat $t=\lfloor\frac{\ln d}{4\ln 2}\rfloor$ times the following instructions, that produce $G^j_{i-1}$ from $G^{j-1}_{i-1}$, and we set $G_i$ to be the last graph in the sequence, $G^t_{i-1}$.
\begin{enumerate}
	\item Let $D^{j-1}_{i-1}$ be the subgraph of $D$ induced by the edges of $G^{j-1}_{i-1}$. Note that the edges incident to $x$ induce a subtournament $T^{j-1}_x$ of $D^{j-1}_{i-1}$, and that $T^0_x$ has order at least $d^{1/2}$. Using Lemma~\ref{lem:balanced}, we select an edge $\{x,y\}$ of $G^{j-1}_{i-1}$ with at least $\lfloor(|T^{j-1}_x|+1)/4\rfloor$ in- and out-neighbours in $T^{j-1}_x$, and put it in $S$.
	\item We obtain $G^j_{i-1}$ from $G^{j-1}_{i-1}$ by eliminating the edge $\{x,y\}$, and either all its in-neighbours or all its out-neighbours in $D^{j-1}_{i-1}$, possibly along with some extra edges. This way, all the edges selected in the future will be either in- or out-neighbours of $\{x,y\}$ in $D$, ensuring that the resulting set $S$ is indeed an acyclic set of $D$. To decide between the two options, let $T_y$ be the subtournament of $D^{j-1}_{i-1}$ induced by the edges incident to $y$. Then, if $\{x,y\}$ has less in-neighbours than out-neighbours in $T_y$, we eliminate the in-neighbours of $\{x,y\}$; otherwise, we eliminate the out-neighbours of $\{x,y\}$. In either case, we refer to them as \emph{eliminated neighbours}.
	\item To end the definition of $G^j_{i-1}$, it remains to specify which are the extra edges that are eliminated from $G^{j-1}_{i-1}$. We remark that this elimination step is done purely in order to simplify the ensuing analysis. Let $P$ be any set of edges of $G^{j-1}_{i-1}$ incident to $y$, that contains all the eliminated neighbours of $\{x,y\}$ incident to $y$, does not contain $\{x,y\}$, and has size $\lfloor(|T_y|-1)/2\rfloor$. Finally, $G^{j}_{i-1}$ is obtained from $G^{j-1}_{i-1}$ by eliminating $\{x,y\}$, its eliminated neighbours, and the rest of edges in $P$. Among the eliminated edges, those that are incident to $x$ are said to be \emph{eliminated at $x$} (or \emph{at $X$}), the others \emph{eliminated at $y$} (or \emph{at $Y$}), and the set $P$ is called a \emph{packet at $y$}.
\end{enumerate}
These instructions can be performed as long as $G^{j-1}_{i-1}$ has one edge incident to $x$. Since
\[\big|T^{t-1}_x\big|
\geq\left\lfloor\frac{\big|T^{t-2}_x\big|+1}{4}\right\rfloor
\geq\frac{\big|T^{t-2}_x\big|-2}{4}\geq\cdots
\geq\frac{\big|T^{0}_x\big|}{4^{t-1}}-\sum_{k=1}^{t-1}\frac{2}{4^k}
\geq\frac{d^{1/2}}{4^{t-1}}-\frac{2}{3}\geq 1,
\]
we will indeed be able to repeat the instructions $t$ times. Thus, during round $i$, we select $t$ edges, eliminate $t$ packets of edges at $Y$, and eliminate at most $d$ edges at $X$.

For a $y\in Y$ and a positive integer $k$, let $p_y(k)$ be the size of the $k$-th packet eliminated at $y$, taking into account all the packets eliminated during the whole process. We note that $p_y(k)$ can be bounded as
\[p_y(k)\leq\begin{cases}
\lfloor\frac{d-1}{2}\rfloor &\text{if $k=1$} \\
\lfloor\frac{p_y(k-1)-1}{2}\rfloor &\text{if $k\geq 2$;}
\end{cases}\] 
therefore, $p_y(k)\leq p(k)\coloneq d/2^{k}$. 

Let $0<c<4$ be a constant. We claim that the process runs for at least $r=\lceil cn\frac{\ln\ln d}{\ln d}\rceil$ rounds. 
Let $E^X_{i}$ and $E^Y_{i}$ be the sets of edges eliminated at $X$ and $Y$ after round $i$; we have that $|E^X_{i}|\leq di$ and $|E^Y_{i}|\leq n\sum_{k=1}^{\lceil ti/n\rceil}p(k)= nd\left(1-2^{-\lceil ti/n\rceil}\right)$. Hence, $G_{i}$ has at least $nd-|E^X_i|-|E^Y_i|\geq nd/2^{\lceil ti/n\rceil}-di$ edges. Recall that round $r$ can be performed as long as $G_{r-1}$ has a vertex with at least $d^{1/2}$ neighbours in $Y$. In terms of the average degree of $G_{r-1}$, a sufficient condition for that is that
\begin{align*}
\left(2^{-\lceil t(r-1)/n\rceil}-\frac{r-1}{n}\right)d &\geq d^{1/2}. 
\end{align*}
Substituting the values of $t$ and $r$, we obtain the sufficient condition
\begin{align*}
2^{-\lceil\frac{\ln d}{4\ln 2}\cdot c\frac{\ln\ln d}{\ln d}\rceil}-c\frac{\ln\ln d}{\ln d} &\geq d^{-1/2} \\
\frac{1}{2}\ln^{-c/4}d-c\frac{\ln\ln d}{\ln d} &\geq d^{-1/2},
\end{align*}
which, since $0<c<4$, is satisfied for $d$ large enough. 

Therefore, the process lasts for at least $r$ rounds, as claimed. Since at each round $t$ edges are selected, we end up with an acyclic set of $D$ of size at least $rt=\Omega(n\ln\ln d)$.
\end{proof}

\vspace{5mm}
\noindent \textbf{AI declaration.} 
No AI was used at any stage of the production of this manuscript.

\vspace{5mm}
\noindent \textbf{Acknowledgements.}
GPS is grateful to Quentin Chuet for an insightful discussion.

\bibliographystyle{abbrv}
\bibliography{refs}

\end{document}